\documentclass[11pt]{amsart}
\usepackage{amstext,amsfonts,amssymb,amscd,amsbsy,amsmath,verbatim, mathrsfs, fullpage}
\usepackage[alphabetic,abbrev,lite]{amsrefs} 
\usepackage{ifthen,tikz}
\usepackage{color}
\usepackage{amsthm}
\usepackage{latexsym}
\usepackage[all]{xy}
\usepackage{enumerate}
\usepackage{mathtools,accents}
\numberwithin{equation}{section}

\newtheorem{lemma}[equation]{Lemma}

\newtheorem{prop}[equation]{Proposition}
\newtheorem{cor}[equation]{Corollary}

\newtheorem{thm}[equation]{Theorem}

\newtheorem{question}[equation]{Question}

\theoremstyle{definition}
\newtheorem{defn}[equation]{Definition}
\newtheorem{example}[equation]{Example}
\newtheorem{notation}[equation]{Notation}

\theoremstyle{remark}
\newtheorem{remark}[equation]{Remark}

\newtheorem{rem}[equation]{Remark}
\newtheorem*{claim*}{Claim}
\newtheorem*{case*}{Case}

\newcommand{\cC}{\mathcal{C}}
\newcommand{\cK}{\mathcal{K}}

\newcommand{\m}{\mathfrak m}
\newcommand{\PP}{\mathbb P}

\newcommand{\ZZ}{\mathbb Z}

\newcommand{\Spec}{\operatorname{Spec}}

\newcommand{\im}{\operatorname{im}}

\newcommand{\id}{\operatorname{id}}

\newcommand{\Pic}{\operatorname{Pic}}

\newcommand{\Hom}{\operatorname{Hom}} 

\newcommand{\cO}{{\mathcal O}}
\newcommand{\kk}{{\bf k}}

\newcommand{\F}{\FF}

\newcommand{\defi}[1]{\textsf{#1}} 

\newcommand{\beq}{\begin{displaymath}}
\newcommand{\eeq}{\end{displaymath}}

\newcommand{\uHom}{\underline{\Hom}}
\def\nc{\newcommand}
\nc{\tors}{\on{tors}}

\def\nc{\newcommand}
\def\on{\operatorname}
\nc{\Q}{\mathbb{Q}}
\nc{\RR}{\mathbf{R}}
\nc{\LL}{\mathbf{L}}
\nc{\xra}{\xrightarrow}
\nc{\xla}{\xleftarrow}

\def\om{\omega}

\def\DM{\operatorname{DM}}
\def\dm{\operatorname{dm}}

\def\F{\mathcal{F}}
\def\coker{\on{coker}}

\nc{\into}{\hookrightarrow}
\nc{\onto}{\twoheadrightarrow}
\nc{\OO}{\mathcal{O}}
\nc{\Z}{\mathbb{Z}}
\nc{\cA}{\mathcal{A}}
\nc{\w}{\widehat}
\nc{\End}{\on{End}}
\nc{\res}{\frac{1}{x_0x_1}}
\nc{\tF}{\widetilde{F}}
\nc{\tG}{\widetilde{G}}
\nc{\tf}{\widetilde{f}}
\nc{\Com}{\on{Com}}
\nc{\exact}{\on{exact}}
\nc{\Xexact}{\text{{$X$}-$\exact$}}
\nc{\G}{\mathbb{G}}
\nc{\cG}{\mathcal{G}}
\nc{\cE}{\mathcal E}
\nc{\cF}{\mathcal F}
\nc{\cR}{\mathcal R}
\nc{\cD}{\mathcal D}
\nc{\cB}{\mathcal B}
\nc{\cT}{\mathcal T}
\nc{\cL}{\mathcal L}

\nc{\bM}{\mathbf M}
\nc{\bN}{\mathbf N}
\nc{\U}{\mathbf U}
\nc{\BM}{\mathbf B \mathbf M}
\nc{\Dsg}{\on{D}_{\on{sg}}}
\nc{\fC}{\mathcal{C}}
\nc{\fG}{\mathcal{G}}
\nc{\N}{\mathbb{N}}

\nc{\del}{\partial}
\nc{\cone}{\on{cone}}
\nc{\D}{\on{D}_{\on{diff}}}
\nc{\DMb}{\on{D}^b_{\DM}}
\nc{\Db}{\on{D}^{\on{b}}}
\nc{\Kb}{\on{K}^{\on{b}}}
\nc{\fm}{\mathfrak{m}}
\nc{\Flag}{\on{Flag}}
\nc{\DMmin}{\DM_{\on{min}}}
\nc{\Ddiff}{\on{D}_{\on{diff}}}
\nc{\Dbdiff}{\on{D}^\on{b}_{\on{diff}}}
\nc{\wO}{\widehat{\OO}}
\nc{\wT}{\widehat{T}}
\nc{\from}{\leftarrow}
\nc{\wLL}{\widetilde{\LL}}
\nc{\augCech}{\widetilde{\cC}}
\nc{\Fold}{\on{Fold}}
\nc{\Ext}{\on{Ext}}
\nc{\RHom}{\on{RHom}}
\nc{\FF}{\mathbf{F}}
\nc{\Comper}{\Com_{\on{per}}}
\nc{\Unfold}{\on{Unfold}}
\nc{\intHom}{\underline{\Hom}}
\nc{\Ex}{ex}
\nc{\tg}{\widetilde{g}}

\nc{\B}{\mathcal{B}}
\nc{\K}{\mathcal{K}}
\nc{\kos}{\on{Kos}}
\nc{\Perf}{\on{Perf}}
\nc{\tR}{\widetilde{\cR}}
\nc{\X}{\mathcal{X}}
\nc{\Cl}{\on{Cl}}
\nc{\fU}{\mathcal{U}}
\nc{\bU}{\mathbf U}
\def\co{\colon}
\def\ce{\coloneqq}
\nc{\st}{\on{st}}

\nc{\coh}{\on{coh}}

\def\D{D}

\nc{\tU}{\U}
\nc{\bC}{\mathbf{C}}
\nc{\aux}{\on{aux}}

\def\phi{\varphi}

\def\I{\mathcal{I}}

\def\T{\mathbf{T}}
\nc\Dsing{D^{sg}}

\def\k{\mathbf{k}}

\def\epsilon{\varepsilon}
\def\w{\mathbf w}

\nc{\soc}{\on{soc}}

\title{Koszul duality for toric varieties}
\author{Michael K. Brown}
\address{Department of Mathematics and Statistics, Auburn University, Auburn, AL}
\email{\texttt{mkb0096@auburn.edu}}

\newcommand{\Manoa}{M\=anoa}
\newcommand{\Hawaii}{Hawai\kern.05em`\kern.05em\relax i}

\author{Daniel Erman}
\address{Department of Mathematics, University of \Hawaii \ at \Manoa, Honolulu, HI}
\email{\texttt{erman@hawaii.edu}}

\def\MR#1{}

  \thanks{The authors were supported by NSF grants
DMS-2200469, DMS-2302373, DMS-2302375, and DMS-2412042}
\date{\today}

\begin{document}
\begin{abstract}
We prove a Koszul duality equivalence for toric varieties. More precisely, we prove that the derived category of a smooth projective toric variety (or stack) is equivalent to a homotopy category of free differential exterior modules satisfying exactness conditions encoded by its irrelevant ideal. 
This gives the first uniform representation of the derived categories of such varieties as homotopy categories. 
We also identify these homotopy categories with analogues of singularity categories, extending a theorem of Buchweitz. 
\end{abstract}
\maketitle
\section{Introduction}
Modeling a derived category via an equivalent homotopy category provides rigid representations of objects and morphisms, often allowing for more explicit expressions of certain invariants.  For projective varieties, even weaker models like the mock homotopy category of Murfet~\cites{murfet2007mock,gillespie2016models} have proven influential; and for toric varieties, there is a vast literature on this theme, encompassing the search for exceptional collections 
\cites{altmann-immaculate,
BFK,BallardEtAl2019ArithmeticToric,BallardEtAl2019ToricFrobenius,BallardEtAl2018arxivDerivedCategories,bernardi-tirabassi,borisov-hua,borisov-orlov-equivariant,borisov-wang,costa-miro-roig0,costa-miro-roig,costa-miro-roig2,dey-lason-michalek,Jerby1,Jerby2,Jerby3,kawamataI,kawamataII,lason-michalek,ohkawa2013frobenius,prabhu-naik,sanchez2023derived,uehara},
window categories \cites{BFK, DHL}, and more.  A famous result in this vein is Beilinson's Theorem~\cite{beilinson}, which describes the derived category of $\PP^n$ as the homotopy category corresponding to the set of line bundles $\cO_{\PP^n}(-n),\dots , \cO_{\PP^n}(-1), \cO_{\PP^n}$, and which inspired the search for strong exceptional collections.  
Another well-known result, which is more relevant for this article, combines the BGG Correspondence~\cite{BGG} and a result of Buchweitz~\cite{buchweitz}*{Theorem 4.4.1} to describe the derived category of $\PP^n$ as a homotopy category over a certain exterior algebra.
\begin{thm}[BGG-Buchweitz Theorem]\label{thm:beilinsonBuchweitz}
Let $E$ be an exterior algebra on $n+1$ degree $-1$ variables.
The (bounded) derived category of $\PP^n$ is equivalent to the homotopy category of exact complexes of (finitely generated) graded free $E$-modules. 
\end{thm}
See \eqref{eqn:bggb} for a more detailed description of this equivalence. Theorem~\ref{thm:beilinsonBuchweitz} is a geometric version of Koszul duality, which powerfully reveals certain invariants.  In standard Koszul duality, there are functors $\LL$ and $\RR$ that relate the derived category of a symmetric algebra $S$ with that of an exterior algebra $E$.  Under these functors, the Hilbert function of a module is encoded as the graded Betti numbers of the corresponding complex of $E$-modules.  The geometric Koszul duality of Theorem~\ref{thm:beilinsonBuchweitz} extends this: for a coherent sheaf $\cE$, the Betti numbers of the corresponding complex of $E$-modules are equal to the ranks of the sheaf cohomology groups of $\cE$ and its twists~$\cE(j)$; this is the main theorem of the theory of Tate resolutions, as pioneered by Eisenbud-Fl{\o}ystad-Schreyer~\cite{EFS}.

In this paper, we generalize Theorem~\ref{thm:beilinsonBuchweitz} to any smooth projective toric variety $X$ (the smoothness assumption may be removed at the cost of replacing $X$ with its associated toric stack).  Let us set the stage with some notation. Let~$S=\kk[x_0, \dots, x_n]$ be the $\Cl(X)$-multigraded Cox ring of~$X$, and let $E$ denote the ``dual'' exterior algebra $\bigwedge_\k(e_0, \dots, e_n)$ of $S$, with $\Cl(X) \oplus \Z$-grading given by~$\deg(e_i) = (-\deg(x_i); -1)$.  In~\cite{BETate} (see also \cite{HHW}) we developed a multigraded version of Koszul duality, including functors $\LL$ and~$\RR$, though this requires passing to the more novel categorical framework of differential $E$-modules (see~\S \ref{subsec:DM} and \S\ref{sec:BGG}). Let $K(\DM(E))$  denote the homotopy category of free differential $E$-modules, and let $K(\dm(E))$ be the subcategory of~$K(\DM(E))$ given by locally finite objects, up to isomorphism (see Definition~\ref{defn:lf}). If $D$ is a free differential $E$-module, and $\cT$ is a set of differential $E$-modules, we say $D$ is \defi{$\cT$-exact} if~$D \otimes_E T$ is exact for all $T\in\cT$. Let $K_{\cT}(\DM(E))$ (resp. $K_{\cT}(\dm(E)))$ be the subcategory of $K(\DM(E))$ (resp. $K(\dm(E))$) given by~$\cT$-exact objects. We will be particularly interested in such a family~$\cT$ arising from the toric variety $X$: let $P_1, \dots, P_t$ be the primary components of the irrelevant ideal~$B$ of $X$. Since $B$ is a squarefree monomial ideal, each~$P_i$ is generated by a subset of the variables~$x_0, \dots, x_n \in S$. For~$1 \le i \le t$, let~$Q_i$ be the ideal in $E$ generated by $\{e_j \text{ : } x_j \notin P_i\}$. 
 Our main result is the following:



\begin{thm}\label{thm:main}
Let $X$ be a smooth projective toric variety, and let $E$ be the Koszul dual exterior algebra of its Cox ring. Set $\I \ce \{E/Q_1, \dots, E/Q_t\}$, where the ideals $Q_1, \dots, Q_t$ are as defined above.   There is an equivalence of categories $D^b(X) \xra{\simeq} K_{\I}(\dm(E))$. 
    
\end{thm}

Objects in $K_\I(\dm(E))$ must also be exact (Proposition~\ref{prop:subset}). Thus, objects in $K_\I(\dm(E))$ should be considered to have additional exactness features beyond ordinary exactness. Let us consider some simple examples. If $X = \PP^n$, then $B = (x_0, \dots, x_n)$, and so $\I = \{E\}$. Thus, $K_\I(\dm(E))$ is the homotopy category of exact, locally finite, free differential $E$-modules. Theorem~\ref{thm:main} thus recovers Theorem~\ref{thm:beilinsonBuchweitz} when $X = \PP^n$, since the category of differential $E$-modules is equivalent, in this case, to the category of complexes of $\Z$-graded $E$-modules (Remark~\ref{rem:complexes}). As another example, if~$X = \PP^1 \times \PP^1$, then $S = \k[x_0, x_1, y_0, y_1]$, and $B = (x_0, x_1) \cap (y_0, y_1)$. Writing $E = \bigwedge_\k(e_0, e_1, f_0, f_1)$, we then have~$\I = \{E / (e_0, e_1), E/(f_0, f_1)\}$. That is, objects in $K_\I(\dm(E))$ are not only exact, but they are exact modulo the sets of exterior variables arising from each $\PP^1$ factor (see Example~\ref{ex:products}).

In general, the picture is the following:

\begin{equation}\label{eqn:functors}
\xymatrix{
D(X)\ar@/^/[r]^-{\check{C}}
&\ar@/^/[l]^-{\widetilde{(-)}}D (S)\ar@/^/[r]^-{\RR}
&\ar@/^/[l]^-{\LL}\rlap{$K(\DM(E))\supseteq K_{\I}(\DM(E)).$}\phantom{D(S)}
}
\hphantom{\supseteq K_{\I}(\dm(E)).}
\end{equation}

\noindent Here, $\check{C}$ denotes the \v{C}ech construction, and $\widetilde{(-)}$ is sheafification. The geometric Koszul duality of $D(X)$ and $K_{\I}(\DM(E))$ extends the algebraic Koszul duality of $D(S)$ and $K(\DM(E))$.\footnote{When a ring $R$ is graded, we always consider the corresponding graded categories, e.g. $D(R)$ denotes the derived category of graded $R$-modules.}  
See also~\cite{lunts25} for a quite different Koszul duality statement involving torus-equivariant sheaves on a smooth toric variety and a certain sheaf of graded algebras on its fan.

Generally, we do not know how to describe $D^b(X)$ in terms of an explicit exceptional collection---King's Conjecture~\cite{king97} proposed such a description, but this was famously proven false~\cites{hille-perling, michalek11, efimov}---and thus there is no  known simple description of $D^b(X)$ as a homotopy category via a full strong exceptional collection. Theorem~\ref{thm:main} thus gives the first uniform description of derived categories of toric varieties as homotopy categories, positively answering~\cite{BETate}*{Question 7.4}.


A key feature of this result  is its connection to singularity categories.  
Given a ring $R$, its \defi{singularity category}~$\Dsing(R)$ is the quotient of its bounded derived category $D^b(R)$ by the subcategory $\Perf(R)$ of perfect complexes:
\[
\Dsing(R) \ce D^b(R) / \Perf(R).
\]
Singularity categories were introduced by Buchweitz in \cite{buchweitz}---where they were called stable derived categories---in his study of the asymptotic homological behavior of Gorenstein rings. They have since become a major object of study due to their connection with matrix factorizations in commutative algebra and algebraic geometry~\cites{Eis80, Orl04}, Landau-Ginzburg models in mirror symmetry and physics~\cites{KO07, Wal05}, knot invariants~\cites{KR08, KR082}, and more. Buchweitz proved that, when $R$ is Gorenstein, $\Dsing(R)$ is equivalent to $K^{ex}(R)$, the homotopy category of exact complexes of finitely generated, projective $R$-modules~\cite{buchweitz}*{Theorem 4.4.1}.  This result is a key component of Theorem~\ref{thm:beilinsonBuchweitz}. In more detail: the BGG equivalence $D^b(S) \xra{\simeq} D^b(E)$ identifies the subcategory~$D^b_\m(S)$ of complexes with support at the irrelevant ideal $\m$ of $\PP^n$ with the subcategory~$\Perf(E)$ of $D^b(E)$. We therefore have a composition of equivalences
\begin{equation}
\label{eqn:bggb}
D^b(\PP^n) \simeq 
\frac{D^b(S)}{D^b_\m(S) }
\xra[\simeq]{\on{BGG}} \frac{D^b(E)}{\Perf(E)} \xra[\simeq]{\on{Buchweitz}} K^{ex}(E). 
\end{equation}
This is the equivalence from Theorem~\ref{thm:beilinsonBuchweitz}. 

Theorem~\ref{thm:main} implies an extension of this result. Let $D^b(\dm(E))$ denote the bounded derived category of differential $E$-modules, i.e. the derived category of locally finite differential $E$-modules with finitely generated homology. 
Given $D \in D^b(\dm(E))$, and a set $\mathcal{T}$ of objects in $D^b(\dm(E))$, we say $D$ is \defi{$\mathcal{T}$-perfect} if it is in the thick subcategory of $D^b(\dm(E))$ generated by (all grading twists of) the objects in~$\mathcal{T}$. Let $\Perf^{\cT}(\dm(E))$ be the subcategory of $D^b(\dm(E))$ given by $\cT$-perfect objects. 
We prove the following (see Corollary~\ref{cor:buchweitz} for the non-smooth statement):
\begin{cor} \label{thm:introBuchweitz}
In the setting of Theorem~\ref{thm:main}, there is an equivalence 
$$
\frac{D^b(\dm(E))}{\Perf^{\I} (\dm(E)) } \simeq K_{\I}(\dm(E)).
$$
\end{cor}

It would be interesting to extend this result from exterior algebras to more general Gorenstein rings, giving a true generalization of Buchweitz's Theorem: 

\begin{question}
\label{question:b}
Can Corollary~\ref{cor:buchweitz} be extended from the exterior algebra $E$ and the set $\I$ to more general Gorenstein rings (or dg-algebras) and sets of objects  in their bounded derived categories? 
\end{question}

A wrinkle in our proof of Theorem~\ref{thm:main} is that it is essential that we pass through unbounded categories.  Specifically, we map $D(X)$ to $D(S)$ via a \v{C}ech construction, which involves modules that are not finitely generated over $S$.  We thus prove new results at the level of unbounded objects, including a multigraded BGG equivalence involving the unbounded derived category of $S$ (Theorem~\ref{thm:unbounded}). 
Passing through the unbounded case clarifies the extent to which the central equivalence between $D^b(X)$ and $K_{\I}(\dm(E))$ (Theorem~\ref{thm:main}) is obtained by restriction of the standard Koszul functors $\LL$ and $\RR$.  Moreover,
in contrast with the case of $\PP^n$, passing through unbounded categories is the only way we know of to obtain our results in the bounded case. Indeed, many results about bounded derived categories are most naturally
proved by passing to a large, compactly generated category. Examples include Rouquier's representability
results in~\cite{rouquierdim}, Lunts-Orlov's proof of uniqueness of
dg-enhancements~\cite{LO10}, Toën's derived Morita theory~\cite{Toen07}, and
the Hopkins--Neeman classification of thick subcategories via localizing
subcategories~\cites{hopkins, neeman92}. 



 Our results lie at the intersection of several lines of work in the literature.  Other approaches to describing the derived category of a toric variety include Kawamata's full exceptional collection~\cite{kawamataI}; the proof in \cite{HHL} of Bondal's conjecture on an explicit set of line bundles generating $D^b(X)$
; the Cox category approach to viewing $D^b(X)$ as a piece of a larger category~\cite{king}; mirror symmetry approaches like \cites{FLTZ11, Kuw20}; and the theory of windows as in \cites{BFK,DHL}. 

Theorem~\ref{thm:main} also fits into the literature on multigraded syzygies.  This has been an active area of research in recent years, with work on multigraded regularity
\cites{bcs-multireg, HSS,MS }, virtual resolutions \cite{BES} and analogues of Beilinson's resolution of the diagonal
\cites{anderson, short-HST, BCHSY, FH, HHL}, $N_p$ and linear strand results \cites{BEsyzygies,linear}, and much more \cites{BCS26, BR26, BE-nonstandard, BS24, BHS2, cobb-curves, DS25, martinova}.  A recurring theme in this literature is that results from the standard graded case do not carry over directly, and that one must change the framework to find the appropriate statements; e.g.\ from minimal free resolutions to virtual resolutions~\cite{BES}, or as in the multigraded BGG correspondence, from complexes of $E$-modules to differential $E$-modules~\cites{BETate,HHW}. Our main results echo this theme, as they involve a novel analogue of the singularity category.

\begin{notation}
Throughout the paper, $\k$ denotes an algebraically closed field of characteristic 0. We index all complexes homologically, unless otherwise noted. If $A$ is an abelian group, $R$ is an $A$-graded ring, and $M, M'$ are $A$-graded $R$-modules, we let $\uHom_R(M, M')$ denote the $A$-graded abelian group whose components $\uHom_R(M, M')_a$ for $a \in A$ are given by~$R$-linear maps from $M$ to~$M'$ of degree $a$. 
\end{notation}

\subsection*{Acknowledgments} We thank Matthew Ballard, Christine Berkesch, David Eisenbud, David Favero, Sheel Ganatra, Daniel Halpern-Leistner, Andrew Hanlon, Srikanth Iyengar, Justin Lyle, Frank-Olaf Schreyer, Mark Walker, and Ryan Watson for inspiring conversations.

\subsection*{AI contribution} The authors used Claude Opus 5.5 for proofreading, and in particular to catch minor errors in some proofs.

\section{Background}
\label{sec:BGGbackground}
In this section, we provide background on differential $E$-modules, which give an appropriate categorical framework for Koszul duality in the multigraded and toric cases.  We also summarize results from the multigraded BGG correspondence that we will use.

Let $S = \k[x_0, \dots, x_n]$, and assume $S$ is graded by an abelian group $A$. Let $E$ denote the exterior algebra $\bigwedge_\k(e_0, \dots, e_n)$, with $A \oplus \Z$-grading given by $\deg(e_i) = (-\deg(x_i); -1)$. Since $E$ is graded commutative, any right $E$-module may be considered canonically as a left $E$-module, and vice versa; see~\cite{BETate}*{Conventions 2.1}.  

\subsection{Differential $E$-modules}
\label{subsec:DM}
A \defi{differential~$E$-module} is an $A \oplus \Z$-graded right $E$-module~$D$ equipped with a map $\del \co D \to D(0; -1)$ of graded $E$-modules such that $\del^2 = 0$. A \defi{morphism} of differential~$E$-modules is a map $f \co (D, \del) \to (D', \del')$ of graded~$E$-modules such that~$\del'f = f\del$. The \defi{homology} of $(D, \del)$ is 
$
H(D, \del) \ce \ker(\del \co D \to D(0; -1)) / \im(\del \co D(0; 1) \to D). 
$ 
We say $(D, \del_D)$ is~\defi{minimal} if the induced differential $\del_D \otimes 1$ on $D \otimes_E \k$ is zero. A \defi{homotopy} between morphisms~$f, g \co (D, \del) \to (D', \del')$ is a map $h \co D \to D'(0;1)$ of graded $E$-modules satisfying the relation~$\del'h + h \del = f - g$. The notions of quasi-isomorphism, homotopy equivalence, and contractibility for differential $E$-modules are defined in the evident way.  Given a morphism  of differential~$E$-modules $f \co (D, \del) \to (D', \del')$, its \defi{mapping cone} is 
$
\cone(f) \ce \left(D' \oplus D(0; -1), \begin{pmatrix} \del' & f \\ 0 &-\del\end{pmatrix}\right).
$
The map $f$ is a quasi-isomorphism if and only if $\cone(f)$ is exact, and it is a homotopy equivalence if and only if $\cone(f)$ is contractible. Given differential~$E$-modules $(D, \del), (D', \del')$, the $A \oplus \Z$-graded~$E$-module $\uHom_E(D, D')$ is a differential $E$-module with differential that sends a degree~$(a;i)$ morphism~$f$ to $\del' f - (-1)^i f \del$. A degree 0 cycle (resp. boundary) in $\uHom_E(D, D')$ is precisely a morphism (resp. nullhomotopic morphism) of differential $E$-modules. 

\begin{example}\label{ex:basic}
    Suppose $n=0$ and $A=0$, so that $S=\kk[x_0]$ and $E=\Lambda_{\kk}(e_0)$.  We have a differential module $(D,\partial)$ with $D=E$ and differential $\partial\colon E \overset{e_0}{\longrightarrow} E(-1)$. However, if we take $A=\ZZ$ and $\deg(x_0)=1$, then the map $E \overset{e_0}{\longrightarrow} E(0;-1)$ does not give a differential $E$-module because it is not degree $0$ in the $A$-grading.  In this case, if we instead take $D\ce\bigoplus_{j\in \ZZ} E(j;0)$, define $\partial_j\colon E(j;0) \to E(j-1;-1)$ to be given by multiplication by $e_0$ for all $j$, and set $\partial\ce\oplus_j \partial_j$, then  $\partial\colon D\to D(0;-1)$ is a differential $E$-module.
\end{example}

Let $\om_E$ denote the canonical module of $E$, i.e. $\om_E \ce \uHom_\k(E, \k).$ 
There is an isomorphism of right $E$-modules $\om_E \cong E(-\sum_{i = 0}^n \deg(x_i);-n-1)$.

\begin{prop}
\label{prop:freeinj}
An $A \oplus \Z$-graded $E$-module $M$ is free if and only if it is injective.
\end{prop}

\begin{proof}
Since $E$ is self-injective and Noetherian, the ``only if" direction is clear. Conversely, suppose $M$ is injective, and let $\soc(M)$  denote its socle. Choose a $\k$-basis $B$ of $\soc(M)$, and let $F$ be the free $E$-module $\bigoplus_{b \in B} \om_E(-\deg(b)) \cdot b$. There is an injective $E$-linear map $f \co \soc(M) \to F$ that sends $b \in B$ to~$b \cdot e_0 \cdots e_n$. By the injectivity of $F$, $f$ extends to a map $\widetilde{f}: M \to F$. The kernel of $\widetilde{f}$ intersects $\soc(M)$ trivially. Since $\soc(M)$ is an essential submodule of $M$, this means $\ker(\widetilde{f}) = 0$. By the injectivity of $M$, the map $\widetilde{f}$ splits $E$-linearly, so $F = \im(\widetilde{f}) \oplus N$ for some submodule $N$. Since $f$ is surjective on socles, we conclude that $\soc(N) = 0$, which implies that $N = 0$. 
\end{proof}

\begin{lemma}
\label{lem:nakayama}
Let $D$ and $D'$ be differential $E$-modules, and let $f \co D \to D'$ be a homotopy equivalence with homotopy inverse $g$.
\begin{enumerate}
\item If $D$ is minimal, then $gf$ is an automorphism. In particular, $f$ is injective, and $g$ is surjective.
\item If $D$ and $D'$ are both minimal, then $D$ and $D'$ are isomorphic. 
\end{enumerate}
\end{lemma}

\begin{proof}
Part (2) is immediate from (1). We have~$gf - \id_{D} = \del_D h + h \del_D$ for some homotopy~$h$. Thus, $gf - \id_D$ is minimal, and hence nilpotent, and so $gf$ is an automorphism.
\end{proof}

\subsection{The multigraded BGG correspondence}
\label{sec:BGG}

Let $\Com(S)$ be the category of complexes of~$A$-graded $S$-modules, and let $\DM(E)$ be the category of differential $E$-modules. 

\begin{remark}
\label{rem:comper}
Let $\Comper(E)$ denote the category of complexes of $E$-modules of the form
$$
\cdots \from N(0; -1) \xla{\del} N \xla{\del} N(0; 1) \from \cdots,
$$
where each differential is the same. A morphism in $\Comper(E)$ is a chain map that is the same in each homological degree. There is an equivalence $\Comper(E) \xra{\simeq} \DM(E)$ \cite{BETate}*{Remark 2.3}.
\end{remark}

\begin{rem}
\label{rem:dga}
The ring $E$ may be considered as an $A$-graded dg-$\k$-algebra with trivial differential and homological grading induced by the $\Z$-grading. The category $\DM(E)$
is equivalent to the category of dg-modules over this dg-algebra \cite{BETate}*{Remark 2.3}. This equivalence sends an object~$D \in \DM(E)$ to itself, considered as a dg-module over $E$. 
\end{rem}

The $A$-graded version of the Bernstein-Gel'fand-Gel'fand (BGG) correspondence~\cite{BGG} gives a pair of functors
$$
\LL \co \DM(E) \to \Com(S), \quad \RR \co \Com(S) \to \DM(E).
$$
The functor $\LL$ sends $D \in \DM(E)$ to the complex with the following terms and differential: 
$$
\LL(D)_j = \bigoplus_{a \in A} S(-a) \otimes_\k D_{(a; j)}, \quad \del_\LL(s \otimes d) = \left(\sum_{i = 0}^n x_is \otimes e_id \right)- s \otimes \del_D(d).
$$
The functor $\RR$ sends $C \in \Com(S)$ to the following differential $E$-module:
$$
\RR(C) = \bigoplus_{j \in \Z} \bigoplus_{a \in A} (C_j)_a \otimes_\k \om_E(-a;-j), \quad  \del_\RR(c \otimes f) = (-1)^j\left(\sum_{i = 0}^n x_i c \otimes e_i f\right) + \del_C(c) \otimes f.
$$

\begin{remark}
\label{rem:complexes}
Suppose $S$ is standard graded. There is an equivalence between $\DM(E)$ and the category of complexes of $\Z$-graded $E$-modules, where $E$ is equipped with the $\Z$-grading such that~$\deg(e_i) = -1$~\cite{BETate}*{\S 2.1}. The functors $\LL$ and $\RR$ coincide, via this equivalence, with the classical BGG functors, as defined, for instance, in \cite{EFS}*{\S 2}.  
\end{remark}

\begin{remark}
\label{rem:socle}
Let $C \in \Com(S)$. There is an isomorphism
$
\uHom_E(\k, \RR(C)) \cong \bigoplus_{j \in \Z, a \in A} (C_j)_a
$
of $A \oplus \Z$-graded complexes of $\k$-vector spaces, where $(C_j)_a$ lies in
degree $(a; j)$, and the differential is given by $\del_C$.
\end{remark}

The $A$-graded BGG correspondence is studied in detail, and in greater generality, by Hawwa-Hoffman-Wang in \cite{HHW}. In that paper, differential $E$-modules are considered as dg-modules (see Remark~\ref{rem:dga}), and the sign conventions in the definitions of the BGG functors are different. See also \cite{BETate}*{\S 2.2} for a detailed discussion of the $A$-graded BGG correspondence.

\begin{prop}
\label{prop:LRproperties}
The functors $\LL$ and $\RR$ have the following properties.
\begin{enumerate}
\item For $C \in \Com(S)$ and $D \in \DM(E)$, there is an isomorphism
$$
\uHom_S(\LL(D), C) \cong \uHom_E(D, \RR(C))
$$
of complexes of $A$-graded $\k$-vector spaces. In particular, $\LL$ is the left adjoint of $\RR$. 
\item The unit and counit of the adjunction in (1) are quasi-isomorphisms. 
\item The functors $\LL$ and $\RR$ are exact, and they commute with mapping cones and colimits. 
\end{enumerate}
\end{prop}

\begin{proof}
Part (1) follows from \cite{HHW}*{Proposition 3}, and (2) is \cite{HHW}*{Proposition 4}. Exactness of $\LL$ and $\RR$ follows from \cite{HHW}*{Proposition 3}. The compatibility of $\LL$ and $\RR$ with mapping cones is a routine check.  The functor $\LL$ commutes with colimits since it is a left adjoint. The commutativity of $\RR$ with colimits is immediate from the definition, since tensor products and direct sums commute with colimits. 
\end{proof}

Let $K(S)$ denote the homotopy category of free complexes of $A$-graded $S$-modules. More precisely: objects in $K(S)$ are free complexes of $A$-graded $S$-modules, and morphisms are chain maps modulo homotopy. Similarly, define~$K(\DM(E))$ to be the homotopy category of free differential~$E$-modules. Given free differential $E$-modules $D, D'$, we have 
$$
\Hom_{K(\DM(E))}(D, D') = H(\uHom_E(D, D'))_{(0;0)},
$$
and similarly for $K(S)$. The functors $\LL$ and $\RR$  are additive and thus preserve homotopy, so they induce functors between homotopy categories. The following is immediate from Proposition~\ref{prop:LRproperties}(1):

\begin{prop}
\label{prop:adjoint}
The functor $\LL \co K(\DM(E)) \to K(S)$ is left adjoint to $\RR \co K(S) \to K(\DM(E))$. 
\end{prop}

Let $\D(S)$ denote the (unbounded) derived category of $A$-graded $S$-modules. Since $S$ has finite global dimension, we have:

\begin{prop}[\cite{PS21}*{Proposition 4.1}] 
\label{prop:derived}
The canonical map $K(S) \to \D(S)$ is an equivalence.
\end{prop}

\section{The multigraded BGG correspondence and the derived category}

Let $S$, $A$, and $E$ be as in \S\ref{sec:BGGbackground}. 
The main goal of this section is to prove Corollaries~\ref{cor:mainBGG} and~\ref{cor:DbBGG}. Corollary~\ref{cor:mainBGG} (resp. Corollary~\ref{cor:DbBGG}) provides the multigraded BGG correspondence for the unbounded (resp. bounded) derived category~$D(S)$, utilizing the functors $\LL$ and $\RR$ to give an equivalence between $D(S)$ and a homotopy category of free differential $E$-modules.  While we are primarily interested in bounded derived categories---particularly the bounded derived category of coherent sheaves on a toric variety---the unbounded result provided by Corollary~\ref{cor:mainBGG} will be essential to our proof of Theorem~\ref{thm:main}.  Unsurprisingly, extending BGG results to the unbounded case introduces technical challenges, which we manage primarily by taking limits of bounded objects in an appropriate manner.


\subsection{Positive multigradings} We will need an $A$-graded analogue of the notion of a positive grading. In this subsection, we recall the definition and discuss a key family of examples. 

\begin{defn}[\cite{BETate}*{Definition A.1}]
\label{defn:pos}
A group homomorphism $\theta \co A \to \Z$ is called a \defi{positive~$A$-grading on $S$} if, for all homogeneous $f \in S \setminus \{0\}$, we have:
\begin{enumerate}
\item $\theta(\deg(f)) \ge 0$, and
\item $\theta(\deg(f)) = 0$ if and only if $f$ is a unit. 
\end{enumerate}
We say $S$ is \defi{positively $A$-graded} if there exists a positive $A$-grading on $S$. 
\end{defn}

\begin{example}[\cite{BETate}*{Example A.2}]
\label{ex:posgrading}
If $X$ is a projective toric variety, then the Cox ring $S$ of $X$ is positively $\Cl(X)$-graded, where $\Cl(X)$ denotes the divisor class group of $X$.  As a specific example, take $X = \FF_r$, the Hirzebruch surface of type $r \ge 0$. That is, $X$ is the projectivization of the vector bundle $\OO \oplus \OO(r)$ on $\PP^1$. We equip $\Cl(X) \cong \Pic(X) \cong \Z^2$ with the basis described in~\cite{BS24}*{Convention 3.1}, so that the Cox ring $S = \k[x_0, x_1, x_2, x_3]$ has the grading determined by setting~$\deg(x_0) = \deg(x_2) = (1, 0)$, $\deg(x_1) = (-r, 1)$, and $\deg(x_3) = (0, 1)$. In this case, the map~$\theta \co \Cl(X) \to \Z$ given by $(a, b) \mapsto a + (r+1)b$ is a positive $\Cl(X)$-grading. 
\end{example}

\begin{defn}[\cite{linear}*{Definition 4.8}]
\label{defn:boundedbelow}
A differential $E$-module $D$ is \defi{bounded below in $A$-degrees} if there exists a positive~$A$-grading $\theta \co A \to \Z$ such that $D_{(a;i)} = 0$ when $\theta(a) \ll 0$. 
\end{defn}

\begin{notation}
\label{nota:le}
If $S$ is equipped with a positive $A$-grading $\theta \co A \to \Z$, and $F$ is a free differential $E$-module, then we let $F^i$ denote the $E$-submodule of $F$ given by summands $E(a; j)$ such that~$\theta(a) = i$, and we set $F^{\le i} \ce \bigoplus_{\ell\le i} F^\ell$. 
\end{notation}




\begin{remark}
In the setting of Notation~\ref{nota:le}, we have $F = F^{\le i}$ for some $i \in \Z$ if and only if $F$ is bounded below in $A$-degrees with respect to $\theta \co A \to \Z$. 
\end{remark}

\subsection{$K$-projective and $K$-injective differential $E$-modules}

We develop in this subsection the basic homological theory of $K$-projective (also known as homotopy projective) and $K$-injective (also known as homotopy injective) resolutions for differential $E$-modules. The main goal is to prove Proposition~\ref{prop:Kinj} parts (5) and (6), which give families of examples of $K$-projective and $K$-injective differential $E$-modules. Differential $E$-modules are equivalent to dg-modules over an appropriate dg-algebra~(Remark~\ref{rem:dga}), and $K$-projective and $K$-injective dg-modules are well-studied (see e.g.~\cite{yekutieli20}), so the results in this subsection are likely known. But since we could not find appropriate references, we provide proofs. 

\begin{defn}
A differential $E$-module $D$ is called \defi{$K$-projective} (resp. \defi{$K$-injective}) if $\uHom_E(D, Z)$ (resp. $\uHom_E(Z, D)$) is exact for all exact differential $E$-modules $Z$. Given a differential $E$-module~$N$, a \defi{$K$-projective (resp. $K$-injective) resolution} is a quasi-isomorphism of the form $D \xra{\simeq} N$ (resp.~$N \xra{\simeq} D$), where $D$ is  $K$-projective (resp. $K$-injective). 
\end{defn}


\begin{remark}
\label{rem:dgKinj}
$K$-projective (resp. $K$-injective) 
differential~$E$-modules correspond, via the equivalence of categories in~Remark~\ref{rem:dga}, to $K$-projective ($K$-injective) 
dg-$E$-modules, as defined in~\cite{yekutieli20}*{Definitions 10.2.1 and 10.1.2}.
\end{remark}





\begin{defn}[\cites{ABI, DM}]
\label{defn:flag}
We say a free differential $E$-module $F$ is a \defi{free flag} if it admits a decomposition~$F = \bigoplus_{i \in \Z} F_i$, where $F_i = 0$ for $i < 0$, and $\del_F(F_i) \subseteq \bigoplus_{j < i} F_j$. 
\end{defn}


The following lemma will be needed in the proof of Proposition~\ref{prop:Kinj}(6):

\begin{lemma}
\label{lem:limit}
Assume $S$ is equipped with a positive $A$-grading. If $F$ is a free differential~$E$-module, then $F = \varprojlim F / F^{\le i}$. 
\end{lemma}

\begin{proof}
Let $g_i \co F/F^{\le i} \to F / F^{\le i +1}$ denote the canonical surjection for all $i$, and let $N$ be a differential~$E$-module such that there are maps $\pi_i \co N \to F / F^{\le i}$ satisfying $\pi_{i+1} = g_i \pi_i$ for all $i$. We define a function $\psi \co N \to F$ as follows. Let $\theta \co A \to \Z$ be the positive $A$-grading with which $S$ is equipped. Let $x \in N$, and suppose $x$ is homogeneous of degree~$(a ; j) \in A \oplus \Z$. Write $\ell \ce \theta(a)$, let~$w \ce \sum_{i = 0}^n \theta(\deg(x_i))$, and set $t \ce -w - \ell -1$. Choose a homogeneous element $y \in F$ such that $\pi_t(x) = y + F^{\le t}$. The element~$y$ is unique, since every homogeneous element $z \in F^{\le t}$ of degree $(a';j')$ satisfies $\theta(a') > \ell$. Moreover, we have 
\begin{equation}
\label{eqn:y}
\pi_i(x) = y + F^{\le i} \quad \text{for all $i \in \Z$.}
\end{equation}
We define~$\psi(x) = y$. Let~$p_i \co F \to F / F^{\le i}$ denote the canonical surjection for all $i$. By~\eqref{eqn:y}, we have~$p_i \psi = \pi_i$ for all $i$, so it suffices to show that~$\psi$ is a morphism of differential $E$-modules. Let~$x \in~N$ be homogeneous. We have $p_i(e\psi(x)) = \pi_i(ex)$ for all homogeneous $e \in E$ and all~$i \in \Z$. By the definition of $\psi$, it follows that $\psi(ex) = e\psi(x)$, and so $\psi$ is $E$-linear. We also have~$p_i(\del_F(\psi(x))) =\pi_i(\del_N(x))$ for all $i \in \Z$, and so once again by the definition of $\psi$, we conclude that $\del_F(\psi(x)) = \psi(\del_N(x))$. Thus, $\psi$ is a morphism of differential $E$-modules. 
\end{proof}

Let $D(\DM(E))$ be the derived category of differential $E$-modules.

\begin{prop}
\label{prop:Kinj}
Let $D$ be a differential $E$-module. 
\begin{enumerate}
\item $D$ admits a $K$-projective and $K$-injective resolution.
\item If $N$ is a differential $E$-module, and $P$ (resp. $I$) is a $K$-projective (resp. $K$-injective) resolution of $D$ (resp. $N$), then the canonical maps
$$
H(\uHom_{E}(P, N))_{(0;0)} \to \Hom_{D(\DM(E))}(D, N) \from H(\uHom_{E}(D, I))_{(0;0)}
$$
are isomorphisms of $\k$-vector spaces.
\item Any two $K$-projective or $K$-injective resolutions of $D$ are  homotopy equivalent.
\item If $F$ and $G$ are free differential $E$-modules, and either $F$ is $K$-projective or $G$ is $K$-injective, then the canonical map~$\Hom_{K(\DM(E))}(F, G) \to \Hom_{D(\DM(E))}(F, G)$ is an isomorphism.
\item If $F$ is a free flag, then $F$ is $K$-projective. 
\item If $F$ is a free differential $E$-module that is bounded below in $A$-degrees, then $F$ is $K$-injective. 
\end{enumerate}
\end{prop}

\begin{proof}[Proof of Proposition~\ref{prop:Kinj}]
Parts (1) and (2) follow, via Remark~\ref{rem:dgKinj}, from standard results on dg-modules:  see \cite{yekutieli20}*{Theorems 10.1.13 and 10.2.9, Corollaries 11.4.26 and 11.6.30}. Parts (3) and~(4) are immediate from~(2). For (5), choose a free flag decomposition $F = \bigoplus_{i \in \Z} F_i$. Clearly~$F$ is $K$-projective when $F_i = 0$ for all $i \ne 0$. When $F_i = 0$ for $i \gg 0$, $F$ is $K$-projective by induction on the largest $i$ such that $F_i \ne 0$, using the exact sequences $0 \to \bigoplus_{j = 0}^{i-1} F_j \to \bigoplus_{j = 0}^i F_j \to F_i \to 0$. In general, given an exact differential $E$-module $Z$, the inverse system $\{\uHom_E(\bigoplus_{j = 0}^i F_j, Z)\}_{i \ge 0}$ satisfies the Mittag-Leffler condition, and so $F$ is $K$-projective. 

We now prove (6). Let $F$ be a free differential $E$-module that is bounded below in $A$-degrees. Let~$\theta \co A \to \Z$ be a positive $A$-grading for $S$ such that $F_{(a;j)} = 0$ when~$\theta(a) \ll 0$. Assume first that the set~$T \ce \{\theta(a) \text{ : } E(a ; j) \text{ is a summand of $F$}\}$ is finite. We argue by induction on the cardinality~$m$ of $T$. If $m = 1$, then $(F, \del_F) = (V \otimes_\k E, \del_V \otimes 1)$ for some~$A \oplus \Z$-graded~$\k$-vector space $V$ equipped with a degree $(0 ; -1)$ $\k$-linear endomorphism $\del_V$ such that~$\del_V^2 = 0$. Thus, $F$ is homotopy equivalent to a free $E$-module with trivial differential, which is clearly $K$-injective. Suppose $m > 1$. Letting $s \ce \min T$, we have a short exact sequence
$$
0 \to F^{\le s} \into F \to F / F^{\le s} \to 0
$$
(see Notation~\ref{nota:le}), and so it follows by induction that $F$ is $K$-injective. For the general case: by Lemma~\ref{lem:limit}, we have $F = \varprojlim F / F^{\le i}$. Thus, for any exact differential~$E$-module $Z$, we have the identification~$\uHom_E(Z, F) = \varprojlim \uHom_E(Z, F / F^{\le i})$. Each short exact sequence
$$
0 \to F^{\le i+1} / F^{\le i} \into F / F^{\le i} \onto F / F^{\le i + 1} \to 0
$$
splits $E$-linearly. We therefore have short exact sequences
$$
0 \to \uHom_E(Z, F^{\le i+1} / F^{\le i}) \into \uHom_E(Z, F / F^{\le i}) \onto \uHom_E(Z, F / F^{\le i + 1}) \to 0.
$$
In particular, the maps $\uHom_E(Z, F / F^{\le i}) \onto \uHom_E(Z, F / F^{\le i + 1})$ are surjective, and so the inverse system $\{\uHom_E(Z, F / F^{\le i})\}_{i \in \Z}$ satisfies the Mittag-Leffler condition. Since each differential~$E$-module $\uHom_E(Z, F / F^{\le i})$~is exact by the case where $T$ is finite, ~$\uHom_E(Z,F)$ is also exact.
\end{proof}

\subsection{Multigraded BGG for the derived category of $S$}

\begin{thm}
\label{thm:unbounded}
If $S$ is positively $A$-graded, then the functors $\LL$ and $\RR$ induce inverse equivalences between $K(S)$ and $K(\DM(E))$.  
\end{thm}

\begin{proof}
By Proposition~\ref{prop:adjoint}, the functors $\LL$ and $\RR$ give an adjunction between $K(S)$ and $K(\DM(E))$. Propositions~\ref{prop:LRproperties}(2) and~\ref{prop:derived} therefore imply that the counit $\LL\RR \to \id_{K(S)}$ is an isomorphism. We conclude that  $\RR \co K(S) \to K(\DM(E))$ is fully faithful. Proposition~\ref{prop:LRproperties}(2) implies that there is a quasi-isomorphism $\k \xra{\simeq} \RR\LL(\k) = \RR(S)$. Thus, by Proposition~\ref{prop:Kinj}(6), $\RR(S)$ is a $K$-injective resolution of $\k$. By Proposition~\ref{prop:freeinj}, Remark~\ref{rem:dga}, and (the $A$-graded version of) \cite{BIK}*{Theorem 4.4}, the objects~$\RR(S)(a; 0)$ for $a \in A$ compactly generate $K(\DM(E))$; that is, each object is compact, and the smallest thick subcategory of $K(\DM(E))$ containing the objects $\RR(S)(a;0)$ and closed under direct sums is $K(\DM(E))$. The image of the functor $\RR \co K(S) \to K(\DM(E))$ is a thick subcategory of~$K(\DM(E))$ that is closed under coproducts and contains the objects $\RR(S)(a; 0)$. Thus, ~$\RR \co K(S) \to K(\DM(E))$ is essentially surjective. 
\end{proof}

\begin{remark}
In the standard graded case, Fl\o ystad has proven that $K(S)$ is equivalent to the homotopy category of cofree differential graded exterior modules: see~\cite{floystad}*{Corollary 5.13}. See also \cite{HHW}*{Theorem 3} for a related result.
\end{remark}

\begin{cor}
\label{cor:mainBGG}
If $S$ is positively $A$-graded, then the functors $\LL$ and $\RR$ induce inverse equivalences between $\D(S)$ and $K(\DM(E))$.
\end{cor}

\begin{proof}
Combine Proposition~\ref{prop:derived} and Theorem~\ref{thm:unbounded}. 
\end{proof}

\begin{remark}
The equivalence $D(S) \xra{\simeq} K(\DM(E))$ in Corollary~\ref{cor:mainBGG} is given, a priori, by first taking a free resolution and then applying the functor $\RR$. We observe that the functor $\RR$ sends quasi-isomorphisms to homotopy equivalences, so the equivalence in Corollary~\ref{cor:mainBGG} is simply given by applying $\RR$. Indeed, it suffices to show
that $\RR(C)$ is contractible when $C$ is exact. The complex~$\LL\RR(C)$ is exact
by Proposition~\ref{prop:LRproperties}(2), and so it is
contractible by Proposition~\ref{prop:derived}. Proposition~\ref{prop:LRproperties}(1)
therefore gives
$
\Hom_{K(\DM(E))}(\RR(C), \RR(C)) \cong H(\uHom_S(\LL\RR(C), C))_{(0;0)} = 0.
$
\end{remark}


\begin{remark}[cf. \cite{Pos11}*{Section 0.5}]
\label{rem:infidelity}
The canonical functor $K(\DM(E)) \to D(\DM(E))$ is not faithful, in general; there exist objects in $K(\DM(E))$ that are exact but not contractible. As a simple example, take $S = \k[x_0]$, with~$\deg(x_0) = 1$, and set $M \ce S[\frac{1}{x_0}]$. The object $\RR(M)$ is exact, and so it is zero in the derived category $\D(\DM(E))$. But by Corollary~\ref{cor:mainBGG}, $\RR(M)$ cannot be contractible, since $M \ne 0$. Since there is a quasi-isomorphism $\LL\RR(M) \xra{\simeq} M$ (Proposition~\ref{prop:LRproperties}(2)), this also shows that~$\LL$ does not preserve quasi-isomorphisms and hence does not induce a functor~$\D(\DM(E)) \to \D(S)$.\footnote{In \cite{BETate}*{Theorem 2.7(c)}, the authors incorrectly state that $\LL$ induces a functor (in fact an equivalence) from~$\D(\DM(E))$ to $D(S)$. This misstatement is used exactly once in \cite{BETate}, namely to prove \cite{BETate}*{Corollary 2.14}. We therefore provide here a proof of \cite{BETate}*{Corollary 2.14}, which is the content of Corollary~\ref{cor:DbBGG}. We include in Corollary~\ref{cor:DbBGG} the assumption that $S$ is positively $A$-graded: this is necessary, as we explain in Example~\ref{ex:positivity}. Also, there is an error in the last line of the proof of \cite{BETate}*{Proposition 2.5}, so we reprove that statement (again with an added positive grading assumption) in Proposition~\ref{prop:DMfg}.} However, the functor $\RR$ does preserve quasi-isomorphisms (this follows from \cite{BETate}*{Proposition 2.11(a)}) and hence induces a functor $D(S) \to D(\DM(E))$.
\end{remark}

\begin{prop}[cf. \cite{BS25}*{Proposition 2.17}]
\label{prop:DMfg}
Assume $S$ is positively $A$-graded. Given a differential $E$-module $D$ with finitely generated homology, there exists a finitely generated differential~$E$-module $N$ and a free flag $F$ (Definition~\ref{defn:flag})  such that there are quasi-isomorphisms $D \xla{\simeq} F \xra{\simeq} N$.
\end{prop}

\begin{proof}
Choose a positive $A$-grading $\theta \co A \to \Z$ for $S$, and set $\psi \ce -\theta$. Twisting appropriately, we may assume $H(D)_{(a;j)} = 0$ when $\psi(a) < 0$. There exists a free flag $F = \bigoplus_{i \ge 0} F_i$ such that (1)~each~$F_i$ is finitely generated, (2) $F_i$ is generated in degrees $(a;j)$ such that $\psi(a) = i$, and (3) there is a quasi-isomorphism $F \xra{\simeq} D$. To construct $F$, one proceeds exactly as in \cite{BBGSTZ}*{Algorithm 2.11}, using $\psi$ to provide the needed positive $\Z$-grading (see also \cite{DM}*{Remark 5.7}, \cite{BETate}*{Theorem B.2}). We refer to~\cite{BS25}*{Proposition 2.16} and~\cite{BEcomputing}*{Algorithm 2.2} for similar approaches.
Next, take $m \ce \sup\{i \text{ : } H(D)_{(a;j)} \ne 0 \text{ and } \psi(a) = i\}$, and let $F'$ denote the differential~$E$-submodule $\bigoplus_{\psi(a) > m, j \in \Z} F_{(a;j)}$ of $F$. The quotient $F/F'$ is finitely generated, and, since $F'$ is exact, the canonical map~$F \to F / F'$ is a quasi-isomorphism.
\end{proof}

\begin{defn}
\label{defn:lf}
An object $D \in \DM(E)$ is \defi{locally finite} if $\sum_{i \in \Z}\dim_\k D_{(a; i)} < \infty$ for all $a \in A$.
\end{defn}

Let~$D^b(S)$ be the bounded derived category of $S$, i.e. the subcategory of~$D(S)$ given by objects~$C$ whose homology $H(C)$ is finitely generated over~$S$.  As in the introduction, let $\dm(E)$ denote the subcategory of $\DM(E)$ given by locally finite objects, and let $D^b(\dm(E))$ denote the bounded derived category of differential $E$-modules, i.e. the subcategory of $D(\DM(E))$ given by locally finite objects with finitely generated homology. By Proposition~\ref{prop:DMfg}, the local finiteness requirement in the definition of $D^b(\dm(E))$ is unnecessary, but we include it for convenience. If $C$ is a bounded complex of finitely generated $S$-modules, then $\RR(C)$ has finitely generated homology by \cite{BETate}*{Proposition 2.11(a)}. It follows that the functor~$\RR \co D(S) \to D(\DM(E))$ (Remark~\ref{rem:infidelity}) induces a functor $D^b(S) \to D^b(\dm(E))$.

\begin{cor}
\label{cor:DbBGG}
If $S$ is positively $A$-graded, then $\RR \co D^b(S) \to D^b(\dm(E))$ is an equivalence.
\end{cor}

\begin{proof}
Let $C$ and $C'$ be bounded complexes of finitely generated $A$-graded $S$-modules. The object $\RR(C')$ is $K$-injective by Proposition~\ref{prop:Kinj}(6). Thus, we have
$$
\Hom_{D(S)}(C, C') \cong \Hom_{K(\DM(E))}(\RR(C), \RR(C')) \cong \Hom_{D(\DM(E))}(\RR(C), \RR(C')),
$$
where the first isomorphism follows from Corollary~\ref{cor:mainBGG} and the second from Proposition~\ref{prop:Kinj}(4). The functor $\RR \co D^b(S) \to D^b(\dm(E))$ is therefore fully faithful. Let $D \in D^b(\dm(E))$. Applying Proposition~\ref{prop:DMfg}, choose a finitely generated differential $E$-module $N$ such that $D \cong N$ in $D^b(\dm(E))$. The object $\LL(N)$ is a bounded complex of finitely generated free modules and hence in $D^b(S)$. By Proposition~\ref{prop:LRproperties}(2), there is an isomorphism $N \cong \RR\LL(N)$ in $D(\DM(E))$.
\end{proof}

\begin{example}
\label{ex:positivity}
Corollary~\ref{cor:DbBGG} is false without the assumption that $S$ is positively~$A$-graded. For instance, suppose $A = 0$, and say $S = \k[x_0]$, so that $E = \bigwedge_\k(e_0)$. We have~$\Hom_{D(S)}(S, S) = S$. On the other hand, we will show that there is an isomorphism $\Hom_{\D(\DM(E))}(\RR(S), \RR(S)) \cong \k[\![x_0 ]\!]$, which demonstrates that $\RR \co D^b(S) \to D^b(\dm(E))$ is not fully faithful. Let $M \ce S[x_0^{-1}] / S \cdot x_0$, considered as a complex concentrated in homological degree $-1$. There are quasi-isomorphisms $\k \xra{\simeq} \RR(S)$ and $\RR(M) \xra{\simeq} \k$. The differential $E$-module $\RR(M)$ is a free flag and hence~$K$-projective (Proposition~\ref{prop:Kinj}(5)), and so there are isomorphisms
$$
\Hom_{\D(\DM(E))}(\RR(S), \RR(S)) \cong \Hom_{\D(\DM(E))}(\kk, \kk) \cong H(\uHom_{E}(\RR(M), \k))_{(0;0)}
$$
by Proposition~\ref{prop:Kinj}(2). Finally, we have $H(\uHom_{E}(\RR(M), \k))_{(0;0)} \cong \k[\![x_0 ]\!]$. 
\end{example}

\begin{remark}
In the setting of Example~\ref{ex:positivity}, we have
$$
H(\uHom_{E}(\k, \RR(S)))_{(0;0)} \cong \k[x_0] \ncong \k[\![x_0 ]\!] \cong \Hom_{\D(\DM(E))}(\k, \k). 
$$ 
Thus,~$\RR(S)$ is not~$K$-injective. However, when $S$ is positively $A$-graded, Proposition~\ref{prop:Kinj}(6) implies that $\RR(S)$ is $K$-injective.
\end{remark}


\section{Koszul duality for toric varieties}
\label{sec:toric}

\subsection{Setup} 
\label{sec:setup}
Our main cases of interest are the derived category of a smooth projective toric variety and the derived category of the toric stack associated to a projective, simplicial toric variety (e.g. the derived category of a weighted projective stack).  Our results hold in a bit greater generality, and so we give our setup in terms of \cite{BCS}*{\S 3}.  Readers who wish to avoid working with stacks may wish to restrict to the case of smooth projective toric varieties; see Remark~\ref{rem:stacky}. 

Let $N$ be a finitely generated free abelian group and $\Sigma$ a rational simplicial fan inside $N_\Q \ce N \otimes_\Z \Q$. Let $\rho_0, \dots, \rho_n$ be the rays in $\Sigma$. We assume $\rho_0, \dots, \rho_n$ span $N_\Q$, and we fix primitive ray generators $b_0, \dots, b_n \in N$ of the rays $\rho_0, \dots, \rho_n$. The elements $b_0, \dots, b_n$ determine a homomorphism~$\beta \co \Z^{n+1} \to N$, and the triple $(N, \Sigma, \beta)$ is called a \emph{stacky fan}. Let $\beta^\vee$ denote the dual map $\Hom_\Z(N, \Z) \to \Hom_\Z(\Z^{n+1}, \Z)$, and set $G \ce \Hom_\Z(\coker(\beta^\vee), \k^*)$. Let $X$ be the toric variety associated to $\Sigma$, $S = \k[x_0, \dots, x_n]$ the Cox ring of $X$, and $B \subseteq S$ its irrelevant ideal. The variety~$Z \ce \Spec(S) \setminus V(B)$ admits a~$G$-action, and the toric stack associated to~$(N, \Sigma, \beta)$ is the quotient $\X \ce [Z / G]$. The stack $\X$ is smooth and Deligne-Mumford~\cite{BCS}*{\S 3}. We say the stack $\X$ is~\defi{projective} if the associated toric variety~$X$ is projective. 

\begin{remark}
\label{rem:stacky}
If the toric variety $X$ is smooth, then the stack $\X$ is equal to $X$. The reader who prefers not to work with stacks may therefore restrict to this case and avoid stacky language entirely. 
\end{remark}


Let $\Com(\X)$ be the category of complexes of quasi-coherent $\OO_\X$-modules, i.e. complexes of quasi-coherent $G$-equivariant $\OO_Z$-modules, and let $D(\X)$ denote its derived category. Let $\D_B(S)$ (resp. $\D_B^b(S)$) be the full subcategory of $\D(S)$ (resp. $D^b(S)$) given by \defi{$B$-torsion complexes}, i.e. complexes~$C$ such that every~$z \in H(C)$ is annihilated by~$B^m$ for some $m \gg 0$ depending on~$z$. There is a canonical functor $\D(S) \to \D(\X)$, which we denote by $C \mapsto \widetilde{C}$, and it induces an equivalence $\D(S) / \D_B(S) \xra{\simeq} \D(\X)$.

The maximal cones of $\Sigma$ determine a $G$-invariant affine open cover of $Z$~\cite{BCS}*{\S 4}. Given a complex $\F$ of quasi-coherent $\OO_\X$-modules, we let $\cC(\F)$ denote the \v{C}ech complex of $\F$ with respect to this open cover, and we let $\cC_*(\F)$ be the complex $\bigoplus_{a \in \Cl(X)} \cC(\F(a))$ of $\Cl(X)$-graded $S$-modules. Let $\RR\Gamma_* \co \D(\X) \to \D(S)$ denote the functor given by $\F \mapsto \cC_*(\F)$; this is a model for the direct sum of all grading twists of the derived global sections functor.

\begin{example}
\label{ex:cech}
Let $X$ be the Hirzebruch surface of type $r$, as in Example~\ref{ex:posgrading}.
In this case, the canonical affine open cover of $Z$ is given by the open sets
$\Spec(S) \setminus V(m)$, where $m$ ranges over the set of monomials
$M = \{x_0x_1, x_0x_3, x_1x_2, x_2x_3\}$. The complex $\cC_*(\OO_X)$
therefore has the form
$$
S[\tfrac{1}{x_0x_1x_2x_3}]
\from
S[\tfrac{1}{x_0x_1x_2x_3}]^{\oplus 4}
\from
\Big(\bigoplus_{i = 0}^3 S[\tfrac{1}{x_0 \cdots \widehat{x_i} \cdots x_3}]\Big)
\oplus S[\tfrac{1}{x_0x_1x_2x_3}]^{\oplus 2}
\from
\bigoplus_{m \in M} S[\tfrac{1}{m}],
$$
with differential given by the usual signed localization maps.
\end{example}

\begin{remark}
Example~\ref{ex:cech} illustrates that the restriction of $\RR\Gamma_*$ to the bounded derived category~$D^b(\X)$ does not take values in~$D^b(S)$; this is why we work with unbounded derived categories. 
\end{remark}

The functor $\RR\Gamma_* \co \D(\X) \to \D(S)$ is fully faithful, and it is the right adjoint to the sheafification map $\D(S) \to \D(\X)$. There is thus a semiorthogonal decomposition
$\D(S) = \langle \RR\Gamma_*(\D(\X)), \D_B(S) \rangle.$

\begin{remark}
\label{rem:technical}
Let $\Perf(\X)$ denote the category of perfect complexes on $\X$. This category coincides with the compact objects in $D(\X)$~\cite{HR17}*{Theorem A and Remark 4.6}. Since~$\X$ is smooth, the inclusion $\Perf(\X) \into D^b(\X)$ is an equivalence~\cite{BLS16}*{Proposition A.2}. 
\end{remark}

\subsection{Toric Tate resolutions}
We now recall the construction of toric Tate resolutions from \cite{BETate}*{\S 3.2}. In fact, we generalize the construction of the Tate resolution of a sheaf on a toric stack to \emph{complexes} of sheaves that are bounded above.  

Let $\K = \bigoplus_{a \in \Cl(X)} \OO_\X(a) \otimes_\k \om_E(-a; 0)$ denote the differential $\OO_\X$-$E$-bimodule (see \cite{BETate}*{Definition 3.4}) equipped with the differential $\del_\K$ given by multiplication on the left by~$\sum_{i = 0}^n x_i \otimes e_i$. 
We now define a functor $\Phi \co \Com(\X) \to \DM(E)$ that is, intuitively, given by the ``Fourier-Mukai transform with kernel $\K$". Specifically: given $\F \in \Com(\X)$, the differential~$E$-module $\Phi(\F)$ is obtained by totalizing the following bicomplex
\begin{equation}
\label{eqn:bicomplex}
\xymatrix{
& \vdots \ar[d] & \vdots \ar[d] & \\
\cdots & \ar[l] \bigoplus_{a \in \Cl(X)} \cC(\F(a))^j \otimes_\k \om_E(-a; i-1) \ar[d]^-{d^{\text{\v{C}ech}} \otimes 1}& \ar[l]_-{\del_{\K}} \ar[d]^-{d^{\text{\v{C}ech}} \otimes 1} \bigoplus_{a \in \Cl(X)} \cC(\F(a))^j \otimes_\k \om_E(-a; i) & \ar[l] \cdots \\
\cdots & \ar[l] \bigoplus_{a \in \Cl(X)} \cC(\F(a))^{j+1} \otimes_\k \om_E(-a; i-1) \ar[d]  & \ar[l]_-{-\del_{\K}} \bigoplus_{a \in \Cl(X)} \cC(\F(a))^{j+1} \otimes_\k \om_E(-a; i ) \ar[d] & \ar[l] \cdots  \\
 & \vdots & \vdots &
}
\end{equation}
(where the $(i, -j)$ position is the top right term) and then applying the equivalence between the categories of 1-periodic $E$-complexes and differential~$E$-modules from Remark~\ref{rem:comper}. We refer the reader to \cite{BETate}*{\S 3.2} for an explanation as to why this functor should be considered an analogue of a Fourier-Mukai transform. 

\begin{remark}
\label{rem:tot}
The direct product and direct sum totalizations of the bicomplex~\eqref{eqn:bicomplex} are equal.
\end{remark}

The functor $\Phi$ admits the following simpler description:


\begin{prop}
\label{prop:tateiso}
The functor $\Phi \co \Com(\X) \to \DM(E)$ is equal to $\RR \circ \RR\Gamma_*$. In particular,~$\Phi$ induces a functor $D(\X) \to K(\DM(E))$. 
\end{prop}

\begin{proof}
Immediate from the definition of $\Phi$ and \cite{BETate}*{Remark 2.9(1)}. 
\end{proof}

As discussed in the introduction, $B$ is a square-free monomial ideal, and so it has a prime decomposition $B = P_1 \cap \cdots \cap P_t$, where each $P_i$ is generated by a subset of the variables in~$S$. 

\begin{remark}
\label{rem:primitive}
The variables that generate the prime ideals~$P_i$ correspond to the rays in the primitive collections of the fan~$\Sigma$~\cite{CLS}*{\S 5.1}.
\end{remark}

Recall that $Q_i$ denotes the ideal of $E$ generated by $\{e_j \text{ : } x_j \notin P_i\}$. We set $\I = \{E/Q_1, \dots, E/Q_t\}$, and we say a free differential module $D$ is \defi{$\I$-exact} if $D \otimes_E T$ is exact for all $T \in \I$.



\begin{remark}
If $D, D'$ are homotopy equivalent differential $E$-modules, then $D$ is $\I$-exact if and only if~$D'$ is $\I$-exact.
\end{remark}

\begin{prop}
\label{prop:subset}
Suppose $D$ is a free differential $E$-module that is $\I$-exact. For any $1 \le i \le t$, if~$Q \subseteq Q_i$ is generated by a (possibly empty) subset of the variables generating $Q_i$, then $D \otimes_E E/Q$ is also exact; in particular, $D$ itself is exact. 
\end{prop}
\begin{proof}
Let $e_j$ be one of the variables generating $Q_i$, and say $Q$ is the ideal generated by the rest of the variables. There is a short exact sequence
$$
0 \to E/Q_i(\deg(x_j); 1) \xra{e_j} E/Q \to E/Q_i \to 0.
$$
Since $D$ is free, tensoring with it preserves this short exact sequence. Thus, $D \otimes_E E/Q$ is exact. Induction now finishes the proof. 
\end{proof}

\begin{example}
\label{ex:products}
    Let $X=\PP^{n_1}\times \PP^{n_2}$ and write $S=\kk[x_0, \dots, x_{n_1+n_2+1}]$, where $x_0, \dots ,x_{n_1}$ correspond to coordinates on the first factor and $x_{n_1+1}, \dots, x_{n_1+n_2+1}$ correspond to coordinates on the second factor.  The irrelevant ideal of $X$ is then
    $
    (x_0, x_1,\dots, x_{n_1}) \cap (x_{n_1+1}, x_{n_1+2}, \dots, x_{n_1+n_2+1})
    $, and so $\I = \{E/(e_0, \dots, e_{n_1}), E/(e_{n_1+1}, \dots, e_{n_1 + n_2 + 1})\}.$
    In this case, the $\I$-exactness properties correspond to the exactness of \emph{strands}, as defined in \cite{EES}*{Notation 3.1}. 
\end{example}


\begin{lemma}
\label{lem:exactness}
If $\F \in \Com(\X)$, then $\Phi(\F)$ is $\I$-exact. 
\end{lemma}

\begin{proof}
Say $1 \le i \le t$, and let $V$ denote the bicomplex obtained by applying the functor $-\otimes_E E/Q_i$ to ~\eqref{eqn:bicomplex}.  Ignoring gradings, the object $\cK$ may be identified with a direct sum of sheafified Koszul complexes on the variables of $S$. The complex~$\K \otimes_E E/Q_i$ is exact, and so the rows of the bicomplex~$V$ are exact. Fix~$(b; \ell) \in \Cl(X) \oplus \Z$. The bicomplex $V_{(b ; \ell)}$ of~$\k$-vector spaces has finitely many columns. Thus, the spectral sequence obtained by filtering $V_{(b;\ell)}$ by rows~\cite{weibel}*{Definition 5.6.2} implies that~$\on{Tot}(V_{(b; \ell)})$ is exact, and so~$\on{Tot}(V)$ is exact.
\end{proof}



\begin{lemma}
\label{lem:EFS}
Let $\F \in \Com(\X)$, and assume $\F_i = 0$ for $i \gg 0$. There exists a minimal free differential $E$-module~$T$ that is homotopy equivalent to $\Phi(\F)$ and such that there is an isomorphism~$\RR^j\Gamma(\X, \F(a)) \cong \uHom_E(\k, T)_{(a;-j)}$ for all~$a \in \Cl(X)$ and $j \in \Z$.
\end{lemma}

\begin{proof}
Recall that $\Phi(\F)$ is given by totalizing the bicomplex~\eqref{eqn:bicomplex} and applying the equivalence in Remark~\ref{rem:comper}. Since $\F_i = 0$ for $i \gg 0$, the rows of~\eqref{eqn:bicomplex} vanish in all sufficiently large vertical degrees. The columns of~\eqref{eqn:bicomplex} are obtained by tensoring complexes of $\k$-vector spaces with free $E$-modules, and so their differentials split $E$-linearly. Moreover, the vertical homology of~\eqref{eqn:bicomplex} in position $(i, -j)$ is $\bigoplus_{a \in \Cl(X)} \RR^{j}\Gamma(\X, \F(a))\otimes_\k \om_E(-a;i)$. We may therefore apply~\cite{EFS}*{Lemma 3.5}, choosing the $\k$-linear splittings of the complexes $\cC(\F(a))$ independently of $i$, to obtain a 1-periodic minimal complex $C$ of free $E$-modules that is homotopy equivalent, via 1-periodic maps and homotopies, to the totalization of~\eqref{eqn:bicomplex} and whose term in degree 0 is
$$
C_0 = \bigoplus_{j \in \Z} \bigoplus_{a \in \Cl(X)} \RR^{j}\Gamma(\X, \F(a))\otimes_\k \om_E(-a;j).
$$
We have $\uHom_E(\k, C_0)_{(a;-j)} \cong \RR^j\Gamma(\X, \F(a))$ for all $a \in \Cl(X)$ and $j \in \Z$. Finally, we take $T$ to be the differential $E$-module given by applying to~$C$ the equivalence in Remark~\ref{rem:comper}.
\end{proof}

The following is a  generalization of \cite{BETate}*{Theorem 3.3}:
\begin{thm}
\label{thm:tate}
Let $\F \in \Com(\X)$, and assume $\F_i = 0$ for $i \gg 0$. There exists $\T(\F) \in K(\DM(E))$ with the following properties:
\begin{enumerate}
\item $\T(\F)$ is homotopy equivalent to $\Phi(\F)$. 
\item $\T(\F)$ is minimal.
\item For any $a \in \Cl(X)$ and $j \in \Z$, we have $\RR^j\Gamma(\X, \F(a)) \cong \uHom_E(\k, \T(\F))_{(a;-j)}$.
\item Suppose $\F_i = 0$ for $i \ne 0$. Let $M$ be a $\Cl(X)$-graded $S$-module such that $\widetilde{M} = \F$ and~$H^0_B(M) = 0$. The injection $M \into \bigoplus_{a \in \Cl(X)} H^0(\X, \F(a))$ induces an injection of differential $E$-modules $\RR(M) \into \T(\F)$. 
\item $\T(\F)$ is $\I$-exact.
\end{enumerate}
\end{thm}

\begin{proof}
Choose $\T(\F)$ to be a differential module $T$ obtained by applying Lemma~\ref{lem:EFS} to $\F$. Parts (1) - (3) are immediate. Part (4) is a consequence of the proof of \cite{BETate}*{Theorem 3.3}; the sheaf~$\F$ is assumed to be coherent in that result, but coherence is not used in the proof. Part (5) follows from (1) and Lemma~\ref{lem:exactness}. 
\end{proof}

The differential $E$-module $\T(\F)$ in Theorem~\ref{thm:tate} is called the \defi{Tate resolution of $\F$}. It follows from Lemma~\ref{lem:nakayama}(2) that Tate resolutions are unique up to isomorphism in $\DM(E)$. We refer the reader to \cite{BETate}*{\S 3.4} for a host of explicit examples of Tate resolutions of sheaves.



\subsection{Koszul duality for the derived category of a projective toric stack}

Assume for the rest of this section that the toric stack $\X$ is projective.

\begin{lemma}
\label{lem:homtensor}
Let $F$ be a free differential $E$-module, let $I \subseteq \{0, \dots, n\}$, and let $J \subseteq E$ be the ideal generated by $\{e_i \text{ : } i \in I\}$.   There is an isomorphism of differential $E$-modules
$$
\uHom_E(E/J, F) \cong \left( F \otimes_E  E/J\right)(\sum_{i \in I}\deg(x_i); |I|).
$$
\end{lemma}

\begin{proof}
We have isomorphisms
$$
\uHom_E(E/J, E)  \cong \uHom_E(E/J, \om_E)(\sum_{i = 0}^n \deg(x_i); n+1) 
 \cong \om_{E/J}(\sum_{i = 0}^n \deg(x_i); n+1),
$$
where the second isomorphism follows from adjunction. The case where $F = E$ is thus a consequence of the isomorphism  $\om_{E/J} \cong E/J(-\sum_{i \notin I} \deg(x_i); -n-1 + |I|)$. Since taking annihilators of modules commutes with direct sums, the desired isomorphism of differential $E$-modules follows. 
\end{proof}

\begin{lemma}
\label{lem:SP}
Let $I \subseteq \{0, \dots, n\}$, let $P = (x_i \text{ : } i \in I) \subseteq S$, and let $Q = (e_i \text{ : } i \notin I) \subseteq E$. 
\begin{enumerate}
\item $\LL(E / Q (-\sum_{i \in I} \deg(x_i); -|I|))$ is the minimal free resolution of $S/P$.
\item There is a quasi-isomorphism $E/Q \xra{\simeq} \RR(S/P)(\sum_{i \in I} \deg(x_i); |I|)$.
\end{enumerate}
\end{lemma}

\begin{proof}
It is straightforward to show that $\LL(E / Q (-\sum_{i \in I} \deg(x_i); -|I|))$ is the Koszul complex on the variables generating $P$. This proves (1). Since the functor $\RR$ preserves quasi-isomorphisms (Remark~\ref{rem:infidelity}), Proposition~\ref{prop:LRproperties}(2) and Part (1) imply that there are quasi-isomorphisms 
$$
E / Q (-\sum_{i \in I} \deg(x_i); -|I|) \xra{\simeq} \RR\LL(E / Q (-\sum_{i \in I} \deg(x_i); -|I|)) \xra{\simeq} \RR(S/P).
$$
Twisting both sides by $(\sum_{i \in I} \deg(x_i); |I|)$ proves (2).
\end{proof}


The next proposition follows from (a $\Cl(X)$-graded version of) a result of Hopkins~\cite{hopkins} (see also~\cite{neeman92}*{Lemma 1.2}):

\begin{prop}[\cite{hopkins}]
\label{prop:hopkins}
The category $D^b_B(S)$ is generated, as a thick subcategory of~$D^b(S)$, by $S/P_i(a)$ for all $1 \le i \le t$ and $a \in \Cl(X)$. 
\end{prop}

Recall that $K_\I(\DM(E))$ denotes the full subcategory of $K(\DM(E))$ given by $\I$-exact objects. Let~$K_{D(\X)}(\DM(E))$ (resp.~$K_{B}(\DM(E))$) be the full subcategory of $K(\DM(E))$ given by the image of~$\RR\Gamma_*(D(\X))$ (resp.~$\D_B(S)$) under the equivalence~$\RR \co \D(S) \xra{\simeq} K(\DM(E))$.  Applying the functor~$\RR$ to the semiorthogonal decomposition $\D(S) = \langle \RR\Gamma_*(\D(\X)), \D_B(S) \rangle$ from \S\ref{sec:setup} gives the semiorthogonal decomposition $K(\DM(E)) = \langle K_{D(\X)}(\DM(E)), K_{B}(\DM(E)) \rangle$.

\begin{thm}
\label{thm:exactunbounded}
If $\X$ is a projective toric stack, then 
$K_{D(\X)}(\DM(E)) = K_\I(\DM(E))$.
\end{thm}

%

\begin{proof}[Proof of Theorem~\ref{thm:exactunbounded}]
Combining Proposition~\ref{prop:tateiso} and Lemma~\ref{lem:exactness} gives that $K_{D(\X)}(\DM(E))$ is contained in $K_{\I}(\DM(E))$. Let $D \in K_\I(\DM(E))$ and~$Y \in K_B(\DM(E))$. Since $K_{D(\X)}(\DM(E))$ is the right orthogonal of $K_B(\DM(E))$ in $K(\DM(E))$, it suffices to show that $\Hom_{K(\DM(E))}(Y, D) = 0$. Applying Theorem~\ref{thm:unbounded}, choose~$C \in D_B(S)$ such that $Y$ is isomorphic in $K(\DM(E))$ to $\RR(C)$. Recall from~\S\ref{sec:setup} that~$P_1, \dots, P_t \subseteq S$ are prime ideals generated by subsets of $\{x_0, \dots, x_n\}$ such that $B = P_1 \cap \cdots \cap P_t$. 

We first consider the case where $C = H_0(C) = S/P(a)$, where $P \in \{P_1, \dots, P_t\}$ and $a \in \Cl(X)$.  We may assume $a = 0$. Let~$I = \{i \text{ : }0 \le i \le n,  \text{ } x_i \in P\}$. Again applying Theorem~\ref{thm:unbounded}, choose~$G$ in $K(S)$ such that $D$ is isomorphic in $K(\DM(E))$ to $\RR(G)$. Let $Q \subseteq E$ be the ideal generated by~$\{e_j \text{ : } j \notin I \}$.  We have the following identifications:
\begin{align*}
\Hom_{K(\DM(E))}(\RR(S/P), D) 
& \cong \Hom_{D(S)}(S/P, G) \\
& \cong \Hom_{D(S)}(\LL(E / Q (-\sum_{i \in I} \deg(x_i); -|I|)), G) \\
& \cong \Hom_{K(S)}(\LL(E / Q (-\sum_{i \in I} \deg(x_i); -|I|)), G) \\
& \cong  H(\uHom_E(E / Q (-\sum_{i \in I} \deg(x_i); -|I|), D))_{(0;0)}.
\end{align*}
 The first isomorphism follows from adjunction, since $\LL\RR(S/P)$ is a free resolution of $S/P$ (Proposition~\ref{prop:LRproperties}(2)). The second isomorphism holds since $\LL(E/ Q(-\sum_{i \in I} \deg(x_i); -|I|))$ is a free resolution of $S/P$ (Lemma~\ref{lem:SP}(1)), the third from Proposition~\ref{prop:derived}, and the fourth from~Proposition~\ref{prop:LRproperties}(1). Finally, $H(\uHom_E(E / Q (-\sum_{i \in I} \deg(x_i); -|I|), D))_{(0;0)} = 0$ by Lemma~\ref{lem:homtensor}.

For the general case, observe that the objects $C \in D_B(S)$ such that $\uHom_{E}(\RR(C), D)$ is exact form a triangulated subcategory of $D_B(S)$ that is closed under direct sums. The smallest such subcategory that contains $D^b_B(S)$ is all of $D_B(S)$. Now apply Proposition~\ref{prop:hopkins}.
\end{proof}

As a consequence, we obtain the toric BGG correspondence for the unbounded derived category:
\begin{cor}
\label{cor:unbounded}
If $\X$ is projective, then the map $\Phi$ induces an equivalence $D(\X) \xra{\simeq} K_{\I}(\DM(E))$.
\end{cor}

\begin{remark}
Since $\Phi = \RR \circ \RR\Gamma_*$, the inverse of the equivalence in Corollary~\ref{cor:unbounded} is given by applying $\LL$ and sheafifying. 
\end{remark}

\begin{example}
When $X = \PP^n$, Corollary~\ref{cor:unbounded} implies that $D(\X)$ is equivalent to the homotopy category of free exact differential $E$-modules. When $X$ is a Hirzebruch surface (see Example~\ref{ex:posgrading}), $D(\X)$ is equivalent to the homotopy category of free differential $E$-modules $D$ such that $D \otimes_E E/Q$ is exact, where $Q$ is the ideal generated by either $e_0, e_2$ or $e_1, e_3$. 
\end{example}

\subsection{Koszul duality for $D^b(\X)$ and an extension of Buchweitz's Theorem}
We have proven a Koszul duality statement for the unbounded derived category $D(\X)$ (Corollary~\ref{cor:unbounded}). We now turn to the bounded derived category $D^b(\X)$. We prove a bounded version of Corollary~\ref{cor:unbounded} (Theorem~\ref{thm:Db}), which implies Theorem~\ref{thm:main} from the introduction. We then obtain Corollary~\ref{thm:introBuchweitz}---the extension of Buchweitz's theorem described in the introduction---as a consequence (Corollary~\ref{cor:buchweitz}). 



\begin{lemma}
\label{lem:Db}
Assume $\X$ is projective, and let $\cC \in D(\X)$. The object $\cC$ lies in $D^b(\X)$ if and only if~$\sum_{i \in \Z} \dim_\k \RR^i\Gamma(\X, \cC(a)) < \infty$ for all $a \in \Cl(X)$.
\end{lemma}

\begin{proof}
Our projectivity assumption immediately gives the ``only if" direction; let us prove the converse. Let $\on{Vect}(\k)$ denote the category of $\k$-vector spaces, and let 
$D^b(\X)^{\on{op}}$ denote the opposite category of $D^b(\X)$. Define a functor $h_{\cC} \co D^b(\X)^{\on{op}} \to \on{Vect}(\k)$ by $h_{\cC}(\F) = \Hom_{D(\X)}(\F, \cC)$. Since~$D^b(\X)$ is generated by $\OO_\X(a)$ for all $a \in \Cl(X)$ (in fact, it is generated by a finite family of line bundles, the Thomsen collection~\cite{HHL}*{Corollary D}), we have $\sum_{i \in \Z} \dim_\k h_{\cC}(\F[i]) < \infty$ for all $\F \in D^b(\X)$. It follows from \cite{rouquierdim}*{Proposition 4.9} that $h_{\cC}$ is a locally finitely presented functor, as defined in \cite{rouquierdim}*{\S 4.1}. Since $\X$ is a smooth stack, $D^b(\X)$ coincides with the subcategory of compact objects in~$D(\X)$, i.e. perfect complexes (Remark~\ref{rem:technical}). The finiteness of the Rouquier dimension of~$D^b(\X)$ (see e.g. \cite{FH}*{Corollary 3.6} or \cite{HHL}*{Corollary E}, which state that the Rouquier dimension of $D^b(\X)$ is equal to $\dim{\X}$) implies that $D^b(\X)$ is strongly finitely generated, in the sense of \cite{rouquierdim}*{\S 3.1}. Finally, the result follows from~\cite{rouquierdim}*{Corollary 4.29}.
\end{proof}

Recall that $K_{\I}(\dm(E))$ is the full subcategory of $K_{\I}(\DM(E))$ given by objects that are isomorphic to locally finite objects (Definition~\ref{defn:lf}).  

\begin{lemma}
\label{lem:finite}
A free differential $E$-module $D$ is locally finite if and only if $$\sum_{i \in \Z} \dim_\k \uHom_E(\k, D)_{(a; i)} < \infty \text{ for all }a \in \Cl(X).
$$
\end{lemma}

\begin{proof}
The ``only if" direction is clear. Conversely, we may restate the hypothesis as follows: for all $a \in \Cl(X)$, the number of summands of $D$ of the form $\om_E(-a; -i)$ for all possible $i$ is finite. Equivalently, for all $a \in \Cl(X)$, the number of summands of $D$ of the form $E(a ; i)$ for all possible~$i$ is finite. Fix~$a \in \Cl(X)$. A summand $E(b;j)$ of $D$ satisfies $E(b;j)_{(a;i)} \ne 0$ for some $i \in \Z$ only if $b$ is an element of the set  $\{c - a \text{ : } E_{(c;t)} \ne 0 \text{ for some $t$}\}$. Since there are only finitely many such $c$, we conclude that there are only finitely many summands $E(b;j)$ of $D$ such that $E(b;j)_{(a;i)} \ne 0$ for some $i \in \Z$, which implies the result.
\end{proof}

The following is our main result, the toric BGG equivalence for the bounded derived category of~$\X$. It was proven in the case of weighted projective stacks in \cite{BETate}*{Theorem 6.1}.

\begin{thm}
\label{thm:Db}
If $\X$ is projective, then the functor $\Phi$ induces an equivalence 
$$
D^b(\X) \xra{\simeq} K_{\I}({\dm}(E)).
$$
\end{thm}

\begin{proof}
By Theorem~\ref{thm:tate}(3) and Lemma~\ref{lem:finite}, if $\F \in D^b(\X)$, then $\Phi(\F) \in K_{\I}({\dm}(E))$. Thus, by~Corollary~\ref{cor:unbounded}, $\Phi \co D^b(\X) \to K_{\I}({\dm}(E))$ is fully faithful. Let $D \in K_{\I}({\dm}(E))$ be locally finite, and choose~$\F \in D(\X)$ such that $D \cong \Phi(\F)$ in $K(\DM(E))$. We must show $\F \in D^b(\X)$. By Lemma~\ref{lem:Db}, it suffices to show that
$\sum_{i \in \Z} \dim_\k \RR^i\Gamma(\X, \F(a)) < \infty$ for all
$a \in \Cl(X)$. Proposition~\ref{prop:tateiso} gives
$\Phi(\F) = \RR\left(\RR\Gamma_*(\F)\right)$, and so Remark~\ref{rem:socle} implies
$$
H\left(\uHom_E(\k, \Phi(\F))\right)_{(a;i)} \cong \RR^{-i}\Gamma(\X, \F(a))
$$
for all $a \in \Cl(X)$ and $i \in \Z$. Since the functor $\uHom_E(\k, - )$ preserves homotopy equivalences of differential $E$-modules, we have an isomorphism  $H\left(\uHom_E(\k, \Phi(\F))\right) \cong H\left(\uHom_E(\k, D)\right)$ of $\Cl(X) \oplus \Z$-graded $\k$-vector spaces. We conclude that
$$
\sum_{i \in \Z} \dim_\k \RR^i\Gamma(\X, \F(a)) = \sum_{i \in \Z} \dim_\k
H\left(\uHom_E(\k, D)\right)_{(a; i)} \le \sum_{i \in \Z} \dim_\k D_{(a; i)} < \infty
$$
for all $a \in \Cl(X)$. 
\end{proof}


Let $\Perf^\I(\dm(E))$ be as defined in the introduction. The following implies Corollary~\ref{thm:introBuchweitz}:

\begin{cor}
\label{cor:buchweitz}
If $\X$ is projective, then there is an equivalence
$$
\frac{D^b(\dm(E))}{\Perf^{\I} (\dm(E)) } \simeq K_\I(\dm(E)).
$$
\end{cor}

\begin{proof}
By Corollary~\ref{cor:DbBGG}, the BGG functor $\RR$ induces an equivalence
\begin{equation}
\label{eqn:BGG}
D^b(S) \xra{\simeq} D^b(\dm(E)). 
\end{equation}
By Lemma~\ref{lem:SP}(2) and Proposition~\ref{prop:hopkins}, \eqref{eqn:BGG} induces the equivalences
$$
D^b(\X) \simeq \frac{D^b(S)}{D^b_B(S)} \xra{\simeq} \frac{D^b(\dm(E))}{\Perf^{\I} (\dm(E)) }.
$$
Now apply Theorem~\ref{thm:Db}.
\end{proof}

\bibliographystyle{amsalpha}
\bibliography{Bibliography2}

\end{document}